\documentclass[11pt]{amsart}
\usepackage[a4paper,hmargin=22.5mm,vmargin=21mm]{geometry}
\usepackage{amsmath,amssymb,amsthm}
\usepackage{xcolor}
\usepackage[hidelinks]{hyperref}

\newtheorem{theorem}{Theorem}
\newtheorem{proposition}[theorem]{Proposition}
\newtheorem{corollary}[theorem]{Corollary}
\newtheorem{lemma}[theorem]{Lemma}
{\theoremstyle{definition}}

\newcommand{\R}{\mathbb R}
\newcommand{\Z}{\mathbb Z}

\DeclareMathOperator{\vol}{vol}
\DeclareMathOperator{\conv}{conv}
\DeclareMathOperator{\spn}{span}

\newcommand{\secmom}{A}
\newcommand{\ball}{\mathbb{B}}
\newcommand{\sph}{\mathbb{S}}
\newcommand{\RR}{\R}
\newcommand{\ZZ}{\Z}

\DeclareMathOperator{\LE}{G}
\DeclareMathOperator{\Vol}{Vol}
\DeclareMathOperator{\rk}{rk}

\DeclareMathOperator{\wdt}{w}
\DeclareMathOperator{\flt}{flt}

\title[The linear bound in discrete slicing]{A proof of the linear bound in Koldobsky's discrete slicing problem}
\author{Ansgar Freyer and Peter van Hintum}
\email{a.freyer@fu-berlin.de} 
\email{peter.vanhintum@math.ethz.ch}

\thanks{AF is supported by the SPP 2458 “Combinatorial Synergies”, funded by the Deutsche Forschungsgemeinschaft (DFG, German Research
Foundation) – 539867386.}
\thanks{PvH is supported by the Forschungsinstitut f\"ur Mathematik (FIM) at ETH Z\"urich.}
\begin{document}
\begin{abstract}
We prove the sharp $O(n)$ bound for the dimension factor in Koldobsky's discrete slicing problem. Regev settled this problem for convex bodies of small volume. For large volume bodies, we improve this bound to $O(\sqrt n)$ by putting the body in isotropic position and comparing lattice counts with volume in its central sections. A byproduct of this is an asymptotically sharp constant in a homogeneous version of the discrete slicing problem.
\end{abstract}
\maketitle

\section{Introduction}

\subsection{Bourgain's Slicing Problem}

Bourgain's slicing conjecture \cite{Bou86} asked whether every convex body $K\subset\R^n$ of volume one has a hyperplane section of $(n-1)$-dimensional volume bounded below by an absolute constant. Klartag and Lehec in a landmark result proved this bound~\cite{KL} building on a result by Guan~\cite{Guan}. Using the homogeneity of the volume and additionally assuming $K$ is origin-symmetric, their result can be stated as
\begin{equation}
\label{eq:bourgain}
 \vol(K)\leq O(1)\,\vol(K)^{\tfrac 1n}\max_{u\in\mathbb{S}^{n-1}}\vol_{n-1}(K\cap u^\perp),
\end{equation}
where the volumes are normalized so that a unit cube of the respective dimension has unit volume. Throughout this paper, the $O$-notation implies an absolute constant.

An equivalent formulation of the slicing inequality \eqref{eq:bourgain} can be phrased in terms of the second moment of the convex body. For $\secmom_K =\frac{1}{\vol(K)} \int_K xx^\top \mathrm dx$, the slicing theorem is equivalent to
\begin{equation}
\label{eq:isotropic}
\det(\secmom_K)^{\tfrac 1 {2n}} \leq O(1) \vol(K)^{\tfrac 1n}.
\end{equation}
The ratio $L_K = \det(\secmom_K)^{\tfrac 1 {2n}} / \vol(K)^{\tfrac 1n}$ is called the \emph{isotropic constant} of $K$. We refer to \cite[Ch.\ 10]{AAGM} for an introduction to the isotropic constant.

\subsection{Generalizations of the Slicing Problem} 
Koldobsky considered extensions of Bourgain's slicing problem to arbitrary Borel measures $\mu$ \cite{Kol14, Kol15}. If the measure $\mu$ has an even, non-negative and continuous density, he proved the inequality
\begin{equation}
\label{eq:koldobsky}
\mu(K)\leq O(\sqrt{n})\,\vol(K)^{\tfrac 1n}\max_{u\in\mathbb{S}^{n-1}}\mu(K\cap u^\perp),
\end{equation}
for origin-symmetric $K$~\cite{Kol14a}. The volume term in the above inequality is necessary to ensure homogeneity in the measure $\mu$.
Klartag and Livshyts showed that the factor $O(\sqrt{n})$ is optimal in this setting~\cite{KLiv}. It is clear that \eqref{eq:koldobsky} has no meaningful analogue for arbitrary atomic (even) measures. One can consider the measure $\mu$ formed by $N$ pairs of antipodal atoms in $\sph^{n-1}$ in generic position. Let $\ball_n$ denote the Euclidean unit ball. Then the corresponding counting measure $\mu$ satisfies $\mu(\ball_n) = 2N$, while $\mu(\ball_n \cap u^\perp) \leq 2(n-1)$.

\subsection{Koldobsky's Lattice Slicing Problem} 

The lattice point enumerator of a set $X\subset\RR^n$ with respect to a lattice $\Lambda\subset \RR^n$ is denoted by $\LE(X,\Lambda) = |X\cap \Lambda|$ and we abbreviate $\LE(X) = \LE(X,\ZZ^n)$. In view of the impossibility of a general analogue of \eqref{eq:koldobsky}, Koldobsky posed the question of finding the best possible constant $c_n >0$ such that
\begin{equation}
\label{eq:Koldobsky2}
\LE(K) \leq c_n\vol(K)^{\tfrac 1n} \max_{y\in\ZZ^n\setminus\{0\}} \LE(K\cap y^\perp)
\end{equation}
holds for all origin-symmetric convex bodies $K\subset\RR^n$ with $\dim(K\cap\ZZ^n) = n$. The assumption that $K$ contains $n$ independent lattice vectors is necessary for the problem to be well-posed: For $\varepsilon K$ with $\varepsilon\searrow 0$ one has $\LE(\varepsilon K) = 1$, while $\vol(\varepsilon K) \searrow 0$. The example of the standard cross-polytope $\conv\{\pm e_1,\dots,\pm e_n\}$ shows that $c_n\geq \Omega(n)$.

The maximum in \eqref{eq:Koldobsky2} is unchanged if we allowed real arbitrary normals. However, in contrast to the classical slicing problem, the requirement that the intersecting subspaces pass through the origin makes the problem difficult. If the maximum is extended to affine sections, it was shown by Henk and the first-named author that the linear lower bound on $c_n$ is also an upper bound~\cite{FH22} via a rather short argument. For central slices, Alexander, Henk and Zvavitch~\cite{AHZ} obtained an exponential upper bound on $c_n$, which was improved to $c_n \leq O(n^3\log(n)^2)$ by Henk and the first-named author~\cite{FH24}.

For convex bodies of small volume, Regev showed that the linear lower bound on $c_n$ is tight~\cite{Regev}. The proof works by drawing a random lattice normal vector according to a discrete Gaussian distribution, see also~\cite{GianKol}. His theorem can be stated as follows:

\begin{theorem}[Regev]
\label{thm:regev}
Let $K\subset\RR^n$ be an origin-symmetric convex body with $\vol(K) \leq 8^{n^2}$ and $\dim(K\cap\ZZ^n) = n$. Then we have
\[
\LE(K) \leq O(n) \vol(K)^{\tfrac 1n} \max_{y\in\ZZ^n\setminus\{0\}} \LE(K\cap y^\perp).
\]
\end{theorem}

In this formulation, the threshold of $8^{n^2}$ could be replaced by $C^{n^2}$ for any fixed $C>0$ with an implied constant depending on $C$. In this paper we consider the complementary case $\vol(K) \geq 8^{n^2}$ for which we obtain a stronger bound.

\begin{theorem}
\label{thm:large_vol}
Let $K\subset\RR^n$ be an origin-symmetric convex body with $\vol(K) \geq 8^{n^2}$. Then we have
\[
\LE(K) \leq O(\sqrt{n}) \vol(K)^{\tfrac 1n} \max_{y\in\ZZ^n\setminus\{0\}} \LE(K\cap y^\perp).
\]
\end{theorem}

The asymptotic order of $\sqrt{n}$ in this case is optimal, as can be seen from (the proof of)~\cite[Theorem 1.5]{FH22}. Our proof relies on the resolution of Bourgain's slicing problem. Apart from that, the proof can be regarded as elementary: It only uses classical facts from convex geometry and the geometry of numbers. Nonetheless, some steps in the proof correspond to stronger theorems in modern literature. We will refer the interested reader to the respective references, but we give an elementary proof to keep the paper self-contained.
Moreover, using the classical estimate $L_K\leq O(\sqrt{n})$ from John's position (cf.\ \cite[Proposition 10.1.9]{AAGM}), instead of using $L_K\leq O(1)$, one readily obtains a linear upper bound in Theorem \ref{thm:large_vol}. This is sufficient to solve Koldobsky's lattice slicing problem.

\begin{corollary}
\label{cor:koldobsky}
Let $K\subset\RR^n$ be an origin-symmetric convex body with $\dim(K\cap\ZZ^n) = n$. Then we have
\[
\LE(K) \leq O(n) \vol(K)^{\tfrac 1n} \max_{y\in\ZZ^n\setminus\{0\}} \LE(K\cap y^\perp)
\]
and the factor $O(n)$ cannot be improved.
\end{corollary}

We want to emphasize that the crux of Corollary \ref{cor:koldobsky} lies in Regev's Theorem \ref{thm:regev} as it covers the case in which the inequality is tight.

The volume factor in \eqref{eq:Koldobsky2} is motivated by the analogy to the case of continuous measures. One obtains a ``fully discrete'' inequality via the simple parity estimate $\vol(K)^\frac 1n \leq 2 \LE(K)^\frac1n$. In this setting the extra condition on the lattice points in $K$ can be omitted.

\begin{corollary}
\label{cor:discrete}
Let $K\subset\RR^n$ be an origin-symmetric convex body. Then we have
\[
\LE(K)^{\frac{n-1}{n}} \leq O(n) \max_{y\in\ZZ^n\setminus\{0\}} \LE(K\cap y^\perp).
\]
\end{corollary}

After an AI proof search it seems likely that the linear bound in Corollary \ref{cor:discrete} is also best possible. This shall be elaborated in a follow-up paper.

\subsection*{Lattice-Normalized Volume}

The proof of Theorem \ref{thm:large_vol} takes a different path than Regev's proof of Theorem \ref{thm:regev}. We first consider the affine invariant analogue of Bourgain's slicing problem in which the volumes are normalized to give a fundamental domain of their ambient space unit volume. More precisely, for a lattice $\Lambda\subset\RR^n$ we write $\Vol(\,\cdot\, ,\Lambda)$ for the Lebesgue measure on $\spn\Lambda$ for which a fundamental domain of $\Lambda$ in its span has measure 1. If $\Lambda$ is of rank $n$, the $(n-1)$-dimensional subspaces that are spanned by vectors from $\Lambda$ are of the form $y^\perp$ where $y$ is a non-zero vector from the dual lattice $\Lambda^\star = \{a\in\RR^n : \langle a,x\rangle \in\ZZ,~\forall x\in \Lambda\}$. The following proposition follows from Minkowski's first theorem applied to the ellipsoid defined by the second moment matrix combined with the bound on the isotropic constant. 

\begin{proposition}
\label{prop:rational_slicing}
Let $K\subset\RR^n$ be an origin-symmetric convex body and let $\Lambda\subset\RR^n$ be a lattice of rank $n$. Then we have
\[
\Vol(K,\Lambda)^{\tfrac{n-1}{n}} \leq O(\sqrt{n}) \max_{y\in\Lambda^\star\setminus\{0\}} \Vol(K\cap y^\perp,\, \Lambda\cap y^\perp).
\]
\end{proposition}

The construction in the proof of \cite[Theorem 1.5]{FH22} shows that the factor $O(\sqrt{n})$ cannot be improved. 
It can be seen by considering the intersection of a random lattice with a large ball.

Theorem \ref{thm:large_vol} will be deduced from Proposition \ref{prop:rational_slicing} by distinguishing two cases. Either $K\cap\Lambda$ is covered by few parallel hyperplanes, in which case the central one must contain many points, or the need for many hyperplanes to cover $K\cap\Lambda$ implies that $\Vol(K,\Lambda)$ and $\Vol(K\cap y^\perp,\, \Lambda\cap y^\perp)$ are good approximations of $|K\cap\Lambda|$ and $|K\cap\Lambda\cap y^\perp|$ respectively.

\subsection*{AI Disclosure}
The proofs rely entirely on ideas of the authors. LLMs have been used in order to obtain elementary arguments that bypass the (subspace) flatness theorems. The paper is human written.

\section{Preliminaries}

Throughout the paper we fix the standard inner product $\langle y,x\rangle$ on $\RR^n$ with standard basis $e_1,\dots,e_n\in\RR^n$. The corresponding Euclidean norm is denoted by $|x|$.
In this section we briefly recall necessary terms and theorems from convex geometry~\cite{AAGM} and geometry of numbers~\cite{GL}. The material is classical and the expert reader may safely skip to the next section.

\subsection{Convex Geometry} In this paper we say that an origin-symmetric convex body $K\subset\RR^n$ is in \emph{John's position} if $\ball_n\subseteq K\subseteq \sqrt{n}\ball_n$ holds. This is a weaker condition than the usual definition in terms of contact points, but it will be sufficient for our purposes. Moreover, $K$ is said to be \emph{isotropic} if $\vol(K)=1$ holds and the second moment $\secmom_K$ is a multiple of the identity matrix. Both John's position and isotropic position can be achieved after applying a linear transformation.

If $K$ is in isotropic position, then \emph{for any} $u\in\sph^{n-1}$ one has
\begin{equation}
\label{eq:hensley}
\frac{1}{O(1)\,L_K} \leq \vol_{n-1}(K\cap u^\perp),
\end{equation}
i.e., \eqref{eq:bourgain} holds (with a different constant) for any central hyperplane section of $K$. Recall that by the resolution of Bourgain's problem, we have $L_K\leq O(1)$ (cf.\ \eqref{eq:isotropic}).

\subsection{Geometry of Numbers} A lattice $\Lambda$ is a discrete subgroup of $\RR^n$. The determinant of $\Lambda$ is the Euclidean volume of a fundamental domain of $\Lambda$ acting on its span. The lattice normalized volume of a convex body $K\subset \spn \Lambda$ is given by
\[
\Vol(K,\Lambda) = \frac{\vol_{\rk(\Lambda)}(K)}{\det\Lambda}.
\]
Since $\det(\ZZ^n) = 1$, the lattice normalized volume with respect to $\ZZ^n$ agrees with the Euclidean volume, i.e., $\Vol(K,\ZZ^n) = \vol(K)$.

For a lattice $\Lambda\subset\RR^n$ of rank $n$, Minkowski's first theorem (on successive minima) states that the length of a shortest non-zero vector $x\in\Lambda$ is upper bounded by
\begin{equation}
\label{eq:minkowski}
|x| \leq \sqrt{n}\det(\Lambda)^{\tfrac 1n}.
\end{equation}
The \emph{dual lattice} of a lattice $\Lambda$ is defined as $\Lambda^\star = \{y\in\spn\Lambda : \langle y,x\rangle \in\ZZ,~\forall x\in\Lambda\}$. It can be thought of as the set of integer-valued linear functions on $\Lambda$. Any hyperplane $H\subset\spn\Lambda$ that is spanned by vectors from $\Lambda$ admits a normal vector from $\Lambda^\star\setminus\{0\}$. The determinant of $\Lambda^\star$ is $\det(\Lambda)^{-1}$ and the determinant of a sublattice $\Lambda\cap y^\perp$, where $y\in\Lambda^\star\setminus\{0\}$ is primitive, can be computed as $\det(\Lambda)|y|$.

The lattice width of a convex body with respect to a lattice is given by
\[
\wdt(K,\Lambda) = \min_{y\in\Lambda^\star\setminus\{0\}} \max_{a,b\in K} \langle y,a-b\rangle.
\]
It is easy to check that the lattice points of $K$ can be covered by at most $\wdt(K,\Lambda) +1$ parallel hyperplanes. If $\Lambda = \ZZ^n$, we write $\wdt(K) = \wdt(K,\ZZ^n)$.

We will also need the notion of Hermite-Korkine-Zolotarev (HKZ) reduced bases. In general, a \emph{basis} of $\Lambda$ is an independent set of vectors that generates $\Lambda$ as a group. A basis $B = (b_n,\dots,b_1)$ is called HKZ-reduced if for the Gram--Schmidt orthogonalization\footnote{The vectors in $V$ are \emph{not} normalized.} $V = (v_n,\dots,v_1)$ the following conditions hold:
\begin{enumerate}
\item $v_j$ is a shortest vector in the rank-$j$ lattice 
\begin{equation}
\label{eq:proj_lat}
\Lambda_j = \pi_{\spn\{b_n,\dots,b_{j+1}\}^\perp} ( \Lambda),
\end{equation}
where $\pi_U$ denotes the orthogonal projection on $U$.
\item The coefficients of $b_j$ in the basis $V$ are bounded in absolute value by $\tfrac 12$ in all directions but $v_j$.
\end{enumerate}
It is easy to see that any lattice admits an HKZ-reduced basis. Such a basis can be thought of as an ``almost orthogonal'' basis of $\Lambda$.

\section{Proofs}

We begin with the proof of the slicing inequality for lattice normalized volume.


\begin{proof}[Proof of Proposition \ref{prop:rational_slicing}]
The claim is invariant under simultaneous linear transformations of $K$ and $\Lambda$. Hence, we can assume that $K$ is isotropic and, in particular, $\vol(K) = 1$. Let $y\in \Lambda^\star$ be a shortest non-zero vector of the dual lattice with respect to the standard Euclidean norm. Then, by Minkowski's first theorem (cf.\ \eqref{eq:minkowski}) we have
\(
|y| \leq \sqrt{n} \det(\Lambda)^{-\tfrac 1n}.
\)
Now, by \eqref{eq:hensley}, we have
\[
\Vol(K\cap y^\perp,\,\Lambda\cap y^\perp)  = \frac{\vol_{n-1}(K\cap y^\perp)}{\det\Lambda\,|y|} \geq \frac{1}{O(1) \det\Lambda \, |y|} \geq  \frac{1}{O(\sqrt{n}) \det(\Lambda)^{(n-1)/n}}
\]
and the claim follows from $\vol(K)=1$.
\end{proof}

The proof of Theorem \ref{thm:large_vol} requires three lemmas. The first one concerns an estimate on the discrepancy between volume and lattice point count in terms of width.

\begin{lemma}
\label{lemma:vol_approx}
Let $K\subset\RR^n$ be an origin-symmetric convex body and let $\Lambda\subset\RR^n$ be a lattice of rank $n$ such that $\wdt(K,\Lambda) \geq n^2$. Then,
\[
\left( 1 - \frac{n^2}{\wdt(K,\Lambda)}\right)^n \Vol(K,\Lambda) \leq \LE(K,\Lambda) \leq \left( 1 + \frac{n^2}{\wdt(K,\Lambda)}\right)^n \Vol(K,\Lambda).
\]
In particular, if $\wdt(K,\Lambda)\geq \Omega(n^3)$ we have
\[
\frac{1}{O(1)} \Vol(K,\Lambda) \leq \LE(K,\Lambda) \leq O(1) \Vol(K,\Lambda).
\]
\end{lemma}

The lemma can be proven for general convex bodies by combining the volume approximation through the covering radius~\cite[Proposition 1.6]{FL22} with the flatness theorem (cf.\ \cite{RR}). That way the factor $n^2$ may be replaced by the so-called flatness constant $\flt(n)$. In \cite{RR} it is shown that $\flt(n) \leq O(n\log(n)^3)$. Shortly before the time of writing, two proofs of $\flt(n) \leq 2n$ have been announced  \cite{SZ,WX}. Here we just prove the weaker bound with an elementary argument in order to keep the proof of the main result self-contained.

\begin{proof}
After applying a linear transformation, we may assume that $K$ is in John's position, i.e., $\ball_n\subseteq K \subseteq \sqrt{n}\ball_n$ holds.
We consider an HKZ-reduced basis $b_n,\dots,b_1$ of $\Lambda$ along with its Gram--Schmidt orthogonalization $v_n,\dots,v_1$ and the lattices $\Lambda_j$ from \eqref{eq:proj_lat}. Let $K_j$ be the orthogonal projection of $K$ on $\spn\Lambda_{j}$. Clearly, we have $\ball_j \subseteq K_j \subseteq \sqrt{n}\ball_j$, where $\ball_j$ refers to the unit ball in $\spn\Lambda_j$.

For the dual lattices we have
\(
\Lambda_j^\star = \Lambda^\star \cap \spn(\Lambda_j).
\)
Hence, we have
\(
\wdt(K_j,\Lambda_j) \geq \wdt(K,\Lambda) .
\)
Let $w_j$ be a shortest vector of the dual lattice $\Lambda_j^\star$. Then, by the Cauchy-Schwarz inequality
\[
|w_j| = \min_{w\in\Lambda_j^\star\setminus\{0\}} \max_{x\in \ball_j} \langle w,x\rangle = \tfrac 12 \wdt(\ball_j,\Lambda_j) \geq \frac{\wdt(K_j,\Lambda_j)}{2\sqrt{n}}.
\]
On the other hand, applying Minkowski's first theorem \eqref{eq:minkowski} to both $\Lambda_j$ and $\Lambda_j^\star$ gives $|v_j||w_j|\leq j$. Hence,
\begin{equation}
\label{eq:vj_est}
|v_j|\leq \frac{2j\sqrt{n}}{\wdt(K,\Lambda)}.
\end{equation}
We consider the rectangular box
\(
P = \sum_{j=1}^n[-\tfrac 12,\tfrac 12]v_j.
\)
By orthogonality and John's position of $K$ we see with \eqref{eq:vj_est} that
\begin{equation}
\label{eq:tile_inclusion}
P \subset \frac 12 \left(\sum_{j=1}^n |v_j|^2\right)^{\tfrac 12} \ball_n \subseteq \frac{n^2}{\wdt(K,\Lambda)} K.
\end{equation}
We claim that $P$ is a tile for $\Lambda$. Recall that by definition of the HKZ-reduced basis we have
\begin{equation}
\label{eq:gs}
b_k = v_k + \sum_{j=k+1}^n \beta_{kj}v_j
\end{equation}
for certain $\beta_{kj}\in [-\tfrac 12,\tfrac 12]$. Hence, $\vol(P) = \det\Lambda$. On the other hand, let $x = \sum_{j=1}^n\alpha_j v_j$ be a point in $\RR^n$. We can subtract an integer multiple of $b_1$ from $x$ to obtain a point $x'$ whose first coordinate in the $v$-basis is in $[-\tfrac 12,\tfrac 12]$. We continue this for the other coordinates and use that by \eqref{eq:gs} the preceding coordinates do not change at each step. That way we construct a lattice vector $b\in\Lambda$ with $x-b\in P$, which shows that $P$ is a tile.

The number of lattice points in $K$ can now be computed as the lattice volume of $(K\cap\Lambda) + P$. In view of \eqref{eq:tile_inclusion} we readily have $(K\cap\Lambda) + P\subseteq (1+n^2/\wdt(K,\Lambda))K$. On the other hand, let $x\in (1-n^2/\wdt(K,\Lambda))K$. We can write $x = b+x'$, where $b\in\Lambda$ and $x'\in P$. Another application of \eqref{eq:tile_inclusion} yields $b = x-x'\in K$ and, thus, we obtain
\[
\left( 1 - \frac{n^2}{\wdt(K,\Lambda)}\right)K \subseteq (K\cap\Lambda) + P \subseteq  \left( 1 + \frac{n^2}{\wdt(K,\Lambda)}\right)K
\]
and the claim follows by computing volumes.
\end{proof}

The next lemma is a slicing-type inequality for the lattice width.

\begin{lemma}
\label{lemma:wdt_slicing}
Let $K$ be an origin-symmetric convex body and let $\Lambda\subset\RR^n$ be a lattice of rank $n$. Let $y\in\Lambda^\star\setminus\{0\}$ be such that $\Vol(K\cap y^\perp,\,\Lambda\cap y^\perp)$ is maximal. Then,
\[
\wdt(K,\Lambda)\leq 2(n-1)\, \wdt(K\cap y^\perp,\,\Lambda\cap y^\perp).
\]
\end{lemma}

\begin{proof}
By linear invariance we can assume that $\Lambda=\Lambda^\star = \ZZ^n$. After a $\mathrm{GL}_n(\ZZ)$ transformation we can further assume that $y=e_n$ and that the lattice width of $K\cap y^\perp$ with respect to $\ZZ^n\cap e_n^\perp = \ZZ^{n-1}$ is attained by $e_1$. Choose $p\in K$ with $p_n=h=\max_{z\in K}z_n$, so that $\wdt(K) \leq 2h$.
We can apply a unimodular shear of the form $e_n \mapsto e_n + k e_1$, $e_i\mapsto e_i$, for $i<n$ and some $k\in \ZZ$ to ensure $|p_1| \leq h/2$. Finally, by homogeneity, we can assume that $\wdt(K\cap e_n^\perp) = 2$.

Consider the function 
\[
f : \RR \to \RR,\quad f(s) = \vol_{n-2}(K\cap e_n^\perp \cap \{x_1=s\}),
\]
which is even, supported on $[-1,1]$ and non-increasing on $[0,\infty)$. Moreover, by Fubini's theorem and the maximality of $e_n^\perp$ we have
\begin{equation}
\label{eq:max_slice_es}
2\int_0^1 f(s)\,\mathrm d s= \vol_{n-1}(K\cap e_n^\perp) \geq \vol_{n-1} (K \cap e_1^\perp).
\end{equation}
To estimate the volume of $K\cap e_1^\perp$, we observe that
\[
(1-t) \left( K \cap e_n^\perp \cap \left \{x_1 = -\frac{tp_1}{1-t} \right\}\right) + tp \subseteq K \cap e_1^\perp \cap \{x_n = ht\}
\]
holds for any $t\in [0,1)$. Taking volumes, one obtains
\[
\vol_{n-2}(K \cap e_1^\perp \cap \{x_n = ht\}) \geq (1-t)^{n-2} f\left(-\tfrac{tp_1}{1-t}\right) \geq (1-t)^{n-2} f\left(\tfrac{th}{2(1-t)}\right)
\]
where the last inequality holds since $f$ is non-increasing and even and $|p_1| \leq h/2$. Using Fubini's theorem again, we, thus, find
\begin{equation}
\label{eq:int_est}
\begin{split} \vol_{n-1}(K\cap e_1^\perp) &= 2h \int_0^1 \vol_{n-2}(K \cap e_1^\perp \cap \{x_n = ht\})\,\mathrm d t\\
&\geq 2h\int_0^1 (1-t)^{n-2}f\left(\tfrac{th}{2(1-t)}\right)\,\mathrm d t = 4 \int_0^\infty \frac{f(s)}{(1+2s/h)^n} \,\mathrm d s,
\end{split}
\end{equation} 
where the last equation follows from the substitution $s = \tfrac{th}{2(1-t)}$. Recall that $f$ is supported on $[-1,1]$, so combining \eqref{eq:max_slice_es} and \eqref{eq:int_est} and applying Chebychev's integral inequality gives
\[\begin{split}
2\int_0^1 f(s)\,\mathrm d s & \geq  4 \int_0^1 \frac{f(s)}{(1+2s/h)^n} \,\mathrm d s \geq 4 \int_0^1 f(s)\,\mathrm d s  \int_0^1 \frac{1}{(1+2s/h)^n} \,\mathrm d s\\
& \geq  4 \int_0^1 f(s)\,\mathrm d s \frac{h}{h+2(n-1)},
\end{split}\]
where the last inequality is obtained by solving the integral and applying Bernoulli's inequality. Rearranging gives
\(
\wdt(K) \leq 2h \leq 4(n-1).
\)
\end{proof}

The final ingredient for the proof of Theorem \ref{thm:large_vol} is the following lemma which can be proven quickly via a parity argument. For a stronger comparison between the maximal lattice point counts in affine and linear sections, see~\cite{FH24}.

\begin{lemma}
\label{lemma:brunn}
Let $K\subset\RR^n$ be an origin-symmetric convex body and let $\Lambda\subset\RR^n$ be a lattice. Moreover, let  $A$ be an affine hyperplane and let $H$ be the linear hyperplane parallel to $A$. Then, \[
\LE(K\cap A,\Lambda)\leq 2^{n-1} \LE(K\cap H, \Lambda).
\]
\end{lemma}

\begin{proof}
Put $\Gamma=H\cap\Lambda$. The points of $K\cap A\cap\Lambda$ occupy at most $[\Gamma:2\Gamma]\leq 2^{n-1}$ classes modulo $2\Gamma$, and in each occupied class fixing a point $y$ gives an injection $x\mapsto(x-y)/2$ into $K\cap\Gamma$ by symmetry and convexity.
\end{proof}

We can now prove Theorem \ref{thm:large_vol}.

\begin{proof}[Proof of Theorem \ref{thm:large_vol}]
First, we assume that $\wdt(K) \leq n^4\leq O(1)4^n\leq O(1) 2^{-n}\vol(K)^{\tfrac 1n}$. Then, there exists a direction $y\in\ZZ^n\setminus\{0\}$ such that the lattice points of $K$ can be covered by at most $O(1)2^{-n}\vol(K)^{\tfrac 1n}$ hyperplanes orthogonal to $y$. Thus, applying Lemma \ref{lemma:brunn} and the pigeonhole principle gives
\[\max_{y\in\ZZ^n\setminus\{0\}} \LE(K\cap y^\perp)\geq 2^{-n}\max_{\text{ hyperplane }A} \LE(K\cap A)\geq 2^{-n}\frac{G(K)}{O(1)2^{-n}\vol(K)^{\tfrac 1n}}
.
\]

Hence, we may from now on assume that $\wdt(K) \geq n^4$. Let $y\in\ZZ^n\setminus\{0\}$ so that $\Vol(K\cap y^\perp,\,\ZZ^n\cap y^\perp)$ is maximal. Then, by Lemma \ref{lemma:vol_approx} and Proposition \ref{prop:rational_slicing} we obtain
\[
\LE(K) \leq O(1) \Vol(K,\ZZ^n) \leq O(\sqrt{n})\Vol(K,\ZZ^n)^{1/n} \Vol(K\cap y^\perp,\,\ZZ^n\cap y^\perp).
\]
Lemma \ref{lemma:wdt_slicing} shows that $\wdt(K\cap y^\perp, \ZZ^n\cap y^\perp) \geq \tfrac 13 n^3$. Hence, another application of Lemma \ref{lemma:vol_approx} gives 
\[
\Vol(K\cap y^\perp,\,\ZZ^n\cap y^\perp) \leq O(1) \LE(K\cap y^\perp)
\]
and the proof is finished.
\end{proof}

\bibliographystyle{abbrv}
\bibliography{literature}

\end{document}